\documentclass[11pt,a4paper,reqno]{amsart}

\usepackage[T1]{fontenc}
\usepackage{lmodern}
\usepackage{microtype}
\usepackage[hmargin=27mm,vmargin=26mm,includehead,headsep=6mm]{geometry}
\usepackage{amssymb,mathrsfs}
\usepackage{enumitem}
\usepackage[hidelinks,pdfusetitle]{hyperref}
\setlist[enumerate]{leftmargin=*,topsep=3pt,itemsep=2pt}
\numberwithin{equation}{section}
\newtheorem{theorem}{Theorem}[section]
\newtheorem{proposition}[theorem]{Proposition}
\newtheorem{lemma}[theorem]{Lemma}
\theoremstyle{definition}
\newtheorem{definition}[theorem]{Definition}
\theoremstyle{remark}
\newtheorem{remark}[theorem]{Remark}

\newcommand{\RR}{\mathbb{R}}
\newcommand{\QQ}{\mathbb{Q}}
\newcommand{\ZZ}{\mathbb{Z}}
\newcommand{\NS}{\mathscr{NS}}
\DeclareMathOperator{\Hit}{Hit}
\DeclareMathOperator{\Mod}{Mod}
\DeclareMathOperator{\SL}{SL}
\DeclareMathOperator{\PGL}{PGL}
\DeclareMathOperator{\tr}{tr}
\DeclareMathOperator{\diag}{diag}
\DeclareMathOperator{\sort}{sort}
\newcommand{\eps}{\varepsilon}

\title[Simple Hilbert length rigidity]{Simple Hilbert Length Rigidity\\
  for Hitchin Representations}
\author{Haolong Wang}
\date{}
\hypersetup{
  pdflang={en},
  pdftitle={Simple Hilbert Length Rigidity for Hitchin Representations},
  pdfsubject={Marked Hilbert length rigidity for surface group representations},
  pdfkeywords={Hitchin representations, marked length spectrum rigidity, Hilbert length,
    nonseparating simple closed curves, mapping class groups, Schottky subgroups}
}

\begin{document}

\begin{abstract}
Let $S$ be a closed connected oriented surface of genus at least three and let $n\ge 3$.
The Hilbert length of a curve is the logarithm of the ratio of the largest to the smallest eigenvalue modulus of its holonomy.
We prove that two Hitchin representations of $\pi_1(S)$ into $\mathrm{PSL}_n(\mathbb{R})$ have equal Hilbert lengths on every nonseparating simple closed curve if and only if one is conjugate in $\mathrm{PGL}_n(\mathbb{R})$ to the other or to its contragredient.
For each $S$ and $n$, we show that it suffices to compare lengths on the orbit of a single such curve under a suitably chosen finite-rank Schottky subgroup of the mapping class group of $S$.
\end{abstract}

\maketitle

\section{Introduction and main results}
A marked hyperbolic metric is determined by the lengths of finitely many simple closed curves~\cite[Introduction]{BCL}. For a Hitchin representation, each curve carries several expansion rates. Measuring the largest one retains the orientation of the curve. Measuring the ratio of the largest to the smallest gives the Hilbert length, which is insensitive both to orientation and to dualizing the representation. We ask whether simple curves detect every other distinction between Hitchin characters.

Let $S=S_g$ be a closed connected oriented surface of genus $g\ge3$ and let $\Gamma=\pi_1(S)$. Fix $n\ge3$. We write $\Hit_n(S)$ for the Hitchin component containing the principal Fuchsian locus. Its points are characters, with conjugacy taken in $\PGL_n(\RR)$. If $\rho\in\Hit_n(S)$ and $\gamma\ne1$, the eigenvalue moduli of a determinant-one lift of $\rho(\gamma)$ have a strict ordering $\mu_1>\cdots>\mu_n>0$. Our normalization of Hilbert length is
\begin{equation}\label{eq:hilbert-definition}
 h_\rho(\gamma)=\log\frac{\mu_1(\rho(\gamma))}{\mu_n(\rho(\gamma))}.
\end{equation}
The ratio is independent of the lift. Inverting a matrix reverses and reciprocates its ordered moduli, so $h_\rho(\gamma^{-1})=h_\rho(\gamma)=h_{\rho^\vee}(\gamma)$ for the contragredient $\rho^\vee(\gamma)=\rho(\gamma)^{-T}$. Write $\NS$ for the unoriented nonseparating simple closed curves up to isotopy. All comparisons below use the same marked class for both representations.

\begin{theorem}\label{thm:main}
For every $g\ge3$, $n\ge3$ and $\rho,\sigma\in\Hit_n(S_g)$,
\begin{equation}\label{eq:main}
 h_\rho(\alpha)=h_\sigma(\alpha)\quad\text{for every }\alpha\in\NS
 \quad\Longleftrightarrow\quad \sigma\in\{\rho,\rho^\vee\}.
\end{equation}
Consequently, equality of the marked Hilbert lengths of all simple closed curves is equivalent to the same conclusion.
\end{theorem}

The difficulty with this test is visible in dimension three. Write $u=x_1-x_2$ and $v=x_2-x_3$ for the gaps of the decreasing, trace-zero logarithmic spectrum. Then
\[
 h=u+v,\qquad x_1=(2u+v)/3,\qquad -x_3=(u+2v)/3.
\]
Thus even $\{x_1,-x_3\}$ varies at fixed $h$. The extra information comes from crossing curves. If $\beta$ meets $\alpha$ once, each $\alpha^k\beta$ is again a nonseparating simple curve. Its length depends on both the eigenvalues of $\alpha$ and the position of the $\beta$-holonomy in an $\alpha$-eigenbasis.

The mapping class group $\Mod(S)$ acts transitively on $\NS$. We ask whether a single orbit under a finitely generated free subgroup already detects the same marked length data. A \emph{Schottky subgroup} of $\Mod(S)$ is a finitely generated free subgroup that is convex cocompact in the sense of Farb and Mosher~\cite{FarbMosher}.

\begin{theorem}\label{thm:orbit}
Let $S$ be a closed connected oriented surface of genus $g\ge3$, and fix $n\ge3$. There exist a nonseparating simple closed curve $\alpha_0$ on $S$ and a finite-rank Schottky subgroup $G<\Mod(S)$ with the following property. For any $\rho,\sigma\in\Hit_n(S)$,
\[
 h_\rho(\beta)=h_\sigma(\beta)\quad\text{for every }\beta\in G\cdot\alpha_0
 \quad\Longleftrightarrow\quad
 \sigma\in\{\rho,\rho^\vee\}.
\]
\end{theorem}

Here $G\cdot\alpha_0=\{a(\alpha_0):a\in G\}$, and equality on the right is equality of projective conjugacy classes. The same curve and subgroup work for all pairs of characters in $\Hit_n(S)$.

\subsection{Related work}\label{subsec:related}
For the full surface group, Bridgeman, Canary, Labourie, and Sambarino proved that the marked spectral radii determine a Hitchin character~\cite[Theorem~1.2]{BCLS}. Projective duality already appears for the full Hilbert spectrum of compact strictly convex real projective orbifolds~\cite{CooperDelp}. For Hitchin representations of arbitrary dimension, full Hilbert rigidity up to duality follows from the independence lemma of Dai and Martone~\cite[Lemma~6.12]{DaiMartone}. Indeed, equality on all conjugacy classes would give a vanishing linear combination of the two Hilbert lengths with coefficients $(1,-1)$, which the lemma excludes for distinct, nondual characters. Carvajales, Dai, Pozzetti, and Wienhard state the resulting ambiguity explicitly~\cite[Remark~7.10]{CDPW}. A related domination result of Gupta~\cite{Gupta} compares each character to a self-dual one with smaller or equal Hilbert length on every class.

For simple curves, Bridgeman, Canary, and Labourie proved spectral-radius rigidity on oriented nonseparating simple closed curves in every dimension~\cite[Theorem~1.1]{BCL}. In dimension three they proved Hilbert length rigidity up to duality on these curves and conjectured the corresponding statement in higher dimensions~\cite[Section~9 and Theorem~9.1]{BCL}. Theorem~\ref{thm:main} proves this conjecture for closed oriented surfaces of genus at least three in every dimension $n\ge4$. The distinction between the simple and full spectra persists in the space of geodesic currents. A limit of weighted simple curves has zero self-intersection, whereas the current of a curve with transverse self-intersections has positive self-intersection~\cite{Bonahon}.

Bridgeman, Canary, and Labourie also obtained finite determination from the traces of a family of nonseparating simple curves~\cite[Theorem~1.2]{BCL}. Ghosh obtained finite determination from Jordan projections on a bounded word ball~\cite{Ghosh}. Theorem~\ref{thm:orbit} uses one Hilbert length per curve, with every curve drawn from the same Schottky orbit.

Audibert and Zshornack used Hamiltonian flows of simple trace functions to connect any two Hitchin characters by finitely many generalized twists~\cite[Section~2]{AudibertZshornack}. Section~\ref{sec:single-full-rank} combines these Hamiltonian directions with matched twists preserving simple Hilbert length equalities.

\subsection{Proof strategy}
For a pair with equal lengths on $\NS$, simultaneous integral twists about $\alpha$ preserve the equalities. Proposition~\ref{prop:joint} extends them to the positive component of the Zariski closure of the simultaneous powers of the two holonomies. A crossing curve measures the width $\max_i v_i-\min_i v_i$ of each logarithmic twist direction $v$. When the adjacent logarithmic gaps of $\alpha$ are rationally independent, the directions fill the trace-zero diagonal space. Its width isometries determine the ordered spectrum of $\alpha$ up to opposition. Twisting intersection-one neighbors synchronizes this choice across curves, proving rigidity on a residual set (Section~\ref{sec:generic}).

To treat the remaining spectra, Section~\ref{sec:nash} first puts the possible counterexamples in a semialgebraic locus. Generic rigidity implies that even its closure has empty interior. A single full-rank curve at a counterexample would supply enough Hamiltonian twist directions to contradict this dimension bound (Section~\ref{sec:single-full-rank}).

Now maximize the rational rank of a curve spectrum over all hypothetical counterexamples. The exterior powers of a crossing holonomy detect every ordered coordinate of a twist direction. At the maximum this forces the rational space of directions to be closed under sorting (Section~\ref{sec:maxrank}). Theorem~\ref{thm:sorting} places each such proper space in the subspace fixed by opposition. Propagating that symmetry across curves gives $h=2\log\mu_1$ on both sides, whereupon Theorem~\ref{thm:spectral-rigidity} rules out the chosen pair. Section~\ref{sec:schottky} then builds a Schottky orbit by adjoining a generator whenever the existing tests fail to distinguish a pair. The ascending chain condition on the resulting ideals ensures that this process terminates.

\section{Preliminaries}\label{sec:background}

Throughout, $S=S_g$ is closed and oriented, $g\ge3$, $n\ge3$, and $\Gamma=\pi_1(S)$. Conjugacy is taken in $\PGL_n(\RR)$. Fix a marked hyperbolic metric $X$ to identify $\partial_\infty\Gamma$ with a circle and to speak of axes in the universal cover.

\subsection{Hitchin representations and spectra}\label{subsec:principal}

The principal homomorphism $\tau_n:\mathrm{PSL}_2(\RR)\to\PGL_n(\RR)$ is induced by $\operatorname{Sym}^{n-1}\RR^2$. Write $M=\Hit_n(S)$ for the component containing the principal Fuchsian characters.

\begin{theorem}[Hitchin~{\cite[Theorem~A]{Hitchin}}]\label{thm:component}
The Hitchin component $M$ is a connected real-analytic manifold diffeomorphic to $\RR^d$, where $d=(2g-2)(n^2-1)$.
\end{theorem}

The holonomy of each nontrivial element also satisfies a pointwise spectral constraint.

\begin{theorem}[Labourie~{\cite[Theorem~1.5]{Labourie}}]\label{thm:standard-hitchin}
Every Hitchin representation is purely loxodromic. In particular, each nontrivial holonomy has a determinant-one representative with positive, pairwise distinct eigenvalues.
\end{theorem}

This representative is unique because a positive real scalar with $n$th power one equals one. Hitchin representations are irreducible. They admit determinant-one lifts by Theorem~\ref{thm:lifting} below. The simple roots of the characteristic polynomial vary analytically in a local lift, and their ordered moduli descend to the character space~\cite[proof of Proposition~10.1]{BCL}. We write $\mu_i(A)$ for these moduli in decreasing order and $h(A)=\log(\mu_1(A)/\mu_n(A))$. Thus $h_\rho(\gamma)=h(\rho(\gamma))$.

\begin{definition}[Spectral notation]\label{def:spectral-notation}
Set $H=\{v\in\RR^n:\sum_i v_i=0\}$ and $\mathfrak a^+=\{v\in H:v_1>\cdots>v_n\}$. For an oriented class $\gamma\ne1$, write $x_{\rho,i}(\gamma)=\log\mu_i(\rho(\gamma))$ and set
\begin{equation}\label{eq:ordered-spec}
 x_\rho(\gamma)=(x_{\rho,1}(\gamma),\ldots,x_{\rho,n}(\gamma))\in\mathfrak a^+,
 \qquad g_i(x)=x_i-x_{i+1}\quad(1\le i<n).
\end{equation}
If $A$ is the positive determinant-one representative of $\rho(\gamma)$ and $\operatorname{spr}$ denotes spectral radius, then
\[
 \log\operatorname{spr}(\textstyle\bigwedge^j A)=\sum_{i=1}^j x_{\rho,i}(\gamma),
 \qquad h_\rho(\gamma)=x_{\rho,1}(\gamma)-x_{\rho,n}(\gamma).
\]
Inversion and contragredience act on ordered spectra by opposition
\[
 \iota(x)=(-x_n,\ldots,-x_1),\qquad
 H^{\mathrm{sd}}=\operatorname{Fix}(\iota)=\{x\in H:x_i=-x_{n+1-i}\}.
\]
We choose an orientation whenever $x_\rho(\alpha)$ or a based representative of $\alpha\in\NS$ is used. Reversing that orientation applies $\iota$ and leaves $h_\rho(\alpha)$ unchanged.
\end{definition}

\subsection{Simple curves and transverse eigenbases}\label{subsec:markings}

For $\alpha,\beta\in\NS$, write $i(\alpha,\beta)$ for their geometric intersection number.

\begin{lemma}\label{lem:curvegraph}
The set $\NS$ is one $\Mod(S)$-orbit, and the graph joining pairs with intersection number one is connected. If $i(\alpha,\beta)=1$, suitable based representatives satisfy that every $\alpha^k\beta$ is nonseparating and simple. The axes of $\alpha$ and $\beta\alpha\beta^{-1}$ have disjoint closures in the compactified universal cover.
\end{lemma}
\begin{proof}
Transitivity follows from the classification of surfaces, and the words $\alpha^k\beta$ are Dehn twists of $\beta$. Extend each nonseparating curve to a cut system. The cut-system graph is connected by moves replacing one curve by a curve meeting it once~\cite{HatcherThurston}. Two members of a cut system have a common intersection-one neighbor, obtained by joining their two pairs of boundary copies by disjoint arcs in the cut surface. This proves connectivity. Since $\beta\notin\langle\alpha\rangle$, the two axes are distinct lifts of the same simple geodesic. They are disjoint by simplicity, and distinct lifts cannot share an endpoint in a cocompact Fuchsian group.
\end{proof}

\begin{theorem}[Bridgeman, Canary, and Labourie~{\cite[Corollary~4.1]{BCL}}]\label{thm:transverse-bases}
If two nontrivial elements have axes with disjoint closures in the compactified universal cover, any $n$ eigenlines selected from their two eigenbases under a Hitchin representation are linearly independent.
\end{theorem}

The same authors show that the largest eigenvalue, measured on oriented simple curves, already determines the character.

\begin{theorem}[Bridgeman, Canary, and Labourie~{\cite[Theorem~1.1]{BCL}}]\label{thm:spectral-rigidity}
If $\rho,\sigma\in M$ satisfy $\log\mu_1(\rho(\gamma))=\log\mu_1(\sigma(\gamma))$ for every oriented nonseparating simple closed curve $\gamma$, then $\rho=\sigma$.
\end{theorem}

\subsection{Cuff spectra and Hamiltonian twists}\label{subsec:flows}

\begin{proposition}[Zhang~{\cite[Proposition~3.5]{Zhang}}]\label{prop:cuff-spectra}
In the modified shear--triangle coordinates associated to a pants decomposition, the ordered cuff spectra form independent factors $(\mathfrak a^+)^{3g-3}$. Consequently, for every $\alpha\in\NS$, the gap vector $(g_i(x_\rho(\alpha)))_{i=1}^{n-1}$ ranges over $\RR_{>0}^{n-1}$ as $\rho$ varies in $M$.
\end{proposition}

\begin{definition}[Centralizer twist]\label{def:centralizer-twist}
Cutting along $\alpha\in\NS$ gives an HNN presentation with boundary elements $\alpha,\alpha'$ and stable letter $\beta$ satisfying $\beta\alpha\beta^{-1}=\alpha'$. In an ordered eigenbasis put $A=\rho(\alpha)$ and $B=\rho(\beta)$. For a positive determinant-one diagonal $C$, define $E_{\alpha,C}\rho$ by fixing the cut subgroup and replacing $B$ by $BC$. Since $C$ centralizes $A$, the relation is preserved. Joining $I$ to $C$ gives a path in $M$. Inserting $C=A^k$ induces an integral Dehn twist with the chosen crossing convention.
\end{definition}
Goldman's symplectic structure identifies the differential of a curve function with the tangent vector of its Hamiltonian flow.

\begin{theorem}[Goldman~{\cite[Section~1]{Goldman1984}}]\label{thm:symplectic}
The invariant pairing $(X,Y)\mapsto\tr(XY)$ on $\mathfrak{sl}_n(\RR)$ induces a symplectic form on $M$.
\end{theorem}

For a nonseparating curve the corresponding flow has a description in the cut surface.

\begin{theorem}[Goldman~{\cite[Theorem~4.7]{Goldman1986}}]\label{thm:goldman-twists}
Let $f$ be a conjugation-invariant differentiable function near the holonomy $A$ of an oriented nonseparating simple curve $\alpha$. Define $F_f(A)\in\mathfrak{sl}_n(\RR)$ by
\[
 \tr(F_f(A)Y)=\left.\frac{d}{dt}\right|_{t=0} f(Ae^{tY})
 \qquad(Y\in\mathfrak{sl}_n(\RR)).
\]
With a compatible choice of the sign of time, the Hamiltonian flow of the curve function $f_\alpha$ multiplies the stable letter on the right by $\exp(tF_f(A))$.
\end{theorem}

For $f=\tr$, the defining pairing gives $F_f(A)=A-(\tr A/n)I$. To select enough such flows, we use the following infinitesimal rigidity result.

\begin{proposition}[Bridgeman, Canary, and Labourie~{\cite[Proposition~10.1]{BCL}}]\label{prop:trace-span}
At every $\rho\in M$, the differentials of lifted traces of oriented nonseparating simple closed curves span $T_\rho^*M$.
\end{proposition}

Locally the positive-spectrum representative differs from a chosen lift by a constant central sign. The corresponding trace differentials therefore have the same spanning property.

\subsection{Semialgebraic and Nash facts}\label{subsec:external}

A semialgebraic set is a finite Boolean combination of polynomial equalities and inequalities. An affine Nash manifold is a semialgebraic real-analytic submanifold of a Euclidean space. A Nash function is real analytic with semialgebraic graph, and $\mathcal N(N)$ denotes its ring on such a manifold $N$.

We first specify the semialgebraic space on which we evaluate word matrices.

\begin{theorem}[Flamm~{\cite[Section~3 and Proposition~9.2]{Flamm}}]\label{thm:lifting}
Every Hitchin representation lifts to $\SL_n(\RR)$. The locus $\widetilde R$ of such lifts is semialgebraic, and the map from this locus to the Hitchin character space is a semialgebraic surjection.
\end{theorem}

The following facts furnish the function rings used in Section~\ref{sec:nash} and control dimension after projection.

\begin{theorem}[Bochnak, Coste, and Roy~{\cite[Chapters~2, 8, and~9]{BCR}}]\label{thm:nash-tools}
\begin{enumerate}[label=\textup{(\roman*)},ref=\textup{(\roman*)}]
 \item\label{item:nash-stratify} A semialgebraic set admits a finite stratification by affine Nash manifolds.
 \item\label{item:nash-ring} The ring $\mathcal N(N)$ of an affine Nash manifold $N$ is Noetherian. A Nash function on the positive component of a split real algebraic torus $T$ is algebraic over its rational function field $\RR(T)$.
 \item\label{item:semialgebraic} A projection of a semialgebraic set is semialgebraic. A semialgebraic set and its closure have the same dimension. In a semialgebraic manifold of dimension $d$, a semialgebraic subset has empty interior exactly when its dimension is less than $d$.
\end{enumerate}
\end{theorem}

\begin{lemma}\label{lem:analytic-avoidance}
Let $N$ be a connected real-analytic manifold. The simultaneous nonvanishing set of countably many nonzero analytic functions on $N$ is a dense $G_\delta$. If an analytic map $f:N\to\RR^m$ has image covered by countably many linear subspaces, its whole image lies in one of them.
\end{lemma}
\begin{proof}
A nonzero analytic function has a closed zero set with empty interior, so the first assertion follows from Baire's theorem. For the second, the closed preimages of the subspaces cover $N$. One has interior by Baire. Every linear equation defining that subspace then vanishes on $f(N)$ by analytic continuation.
\end{proof}

\subsection{Algebraic tori, rational rank and root systems}\label{subsec:characters}

For a split real torus $T$, write $T^+$ for its positive real identity component. A real linear subspace is $\QQ$-defined if it has a basis with rational coordinates.

\begin{lemma}\label{lem:cyclic-torus}
For $a=(e^{z_1},\ldots,e^{z_N})\in(\RR_{>0})^N$, its cyclic Zariski closure $T\subset\mathbb G_m^N$ is a connected split torus, defined by
\[
 t^m=1\quad(m\in\ZZ^N,\ m\cdot z=0).
\]
The coordinatewise logarithm identifies $T^+$ with the smallest $\QQ$-defined real subspace containing $z$.
\end{lemma}
\begin{proof}
If a Laurent polynomial vanishes at every $a^k$, group its monomials by the value of $a^m$. Vandermonde independence forces the coefficient sum in each group to vanish. Differences of monomials in each group are generated by the displayed relations, so these equations define $T$. Their lattice is saturated, since $e^{q\,m\cdot z}=1$ implies $m\cdot z=0$ for $q\ne0$. Character-lattice duality makes $T$ connected and split~\cite[Chapter~12]{Milne}. Taking logarithms proves the last assertion.
\end{proof}

\begin{definition}[Rational spectral space]\label{def:rational-rank}
For $x\in H$, put
\begin{equation}\label{eq:min-rational-space}
 U_x=\{v\in H:m\cdot v=0\text{ for every }m\in\ZZ^n\text{ with }m\cdot x=0\}.
\end{equation}
The space $U_x$ is the logarithm of the positive cyclic closure of $\diag(e^{x_i})$ by Lemma~\ref{lem:cyclic-torus}. Its dimension $r(x)$ equals the $\QQ$-rank of the coordinates of $x$, hence of the gaps $g_i(x)$, since the gap map on $H$ is a rational linear isomorphism. A spectrum is \emph{nonresonant} when $r(x)=n-1$.
\end{definition}

For $v\in H$, $\sort(v)$ is its coordinate permutation in weakly decreasing order. We use the following standard root-system facts in Section~\ref{sec:classification}. A reduced crystallographic root system is a finite spanning set $R$ of nonzero vectors in a Euclidean space, invariant under its root reflections, with $R\cap\RR a=\{a,-a\}$ and $2\langle b,a\rangle/\langle a,a\rangle\in\ZZ$ for $a,b\in R$. Its Weyl group is generated by these reflections.

\begin{theorem}[Humphreys~{\cite[Chapters~1--3]{Humphreys}}]\label{thm:root-classification}
Every reduced crystallographic root system decomposes orthogonally into irreducible root systems. Among the irreducible types, those for which the Weyl group does not contain $-I$ are $A_q$ for $q\ge2$, $D_q$ for odd $q\ge5$, and $E_6$. In the standard model, the $A_q$ root directions are $e_i-e_j$ in the trace-zero subspace of $\RR^{q+1}$. The $D_q$ root directions are $\pm e_i\pm e_j$ in $\RR^q$, and the Weyl group consists of permutations and even sign changes.
\end{theorem}

For the exceptional type $E_6$, we give the coordinates in Section~\ref{sec:classification}, following Etingof~\cite[Lecture~23, Section~23.6]{Etingof}.

\subsection{Measured laminations and Schottky extensions}\label{subsec:orbits}

Write $\mathcal{ML}(S)$ for the space of measured laminations and $\mathbb P\mathcal{ML}(S)$ for its projectivization. Hilbert lengths extend from curves to this space by intersection with a geodesic current.

\begin{theorem}[Bridgeman, Canary, Labourie, and Sambarino~{\cite[Theorem~1.3]{SimpleRootFlows}}]\label{thm:lamination-input}
For each $\rho\in M$ there is a Liouville current whose intersection with a closed curve $\alpha$ is $h_\rho(\alpha)$, with the normalization of~\eqref{eq:hilbert-definition}.
\end{theorem}

We push the Liouville current forward under the map that forgets the orientation of a geodesic. This pushforward preserves the intersection pairing~\cite[Section~2.3]{SimpleRootFlows}. By continuity and homogeneity of the intersection pairing~\cite{Bonahon}, this gives a continuous homogeneous function $H_\rho$ on $\mathcal{ML}(S)$ with $H_\rho(t\alpha)=t h_\rho(\alpha)$ for $t\ge0$. Martone and Zhang~\cite[Theorem~1.1]{MartoneZhang} give a current construction for positively ratioed representations. To choose curves in a prescribed open set of projective classes, we also use the dynamics of the mapping class group.

\begin{theorem}[Fathi~{\cite[Expos\'e~6, Sections~V and~VII, Theorem~VII.2]{Fathi}}]\label{thm:minimal}
The space $\mathbb P\mathcal{ML}(S)$ is compact, and the action of $\Mod(S)$ on it is minimal.
\end{theorem}

Fix the uniform probability measure $\mu$ on a finite symmetric generating set of $\Mod(S)$, and write $\mu^{*k}$ for its $k$-fold convolution. For our closed surface of genus at least three, $\Mod(S)$ has trivial center and this walk satisfies the hypotheses of the following random extension theorem.

\begin{theorem}[Abbott and Hull~{\cite[Theorem~1.7]{AbbottHull}}]\label{thm:random-extension}
Let $K<\Mod(S)$ be convex cocompact. Let $B_K$ be the set of infinite-order mapping classes $a$ for which the natural map $K*\langle a\rangle\to\langle K,a\rangle$ is an isomorphism and $\langle K,a\rangle$ is convex cocompact. Then $\mu^{*k}(B_K)\to1$ as $k\to\infty$.
\end{theorem}

\section{Nash finite determination and the bad-pair locus}\label{sec:nash}

We need to project the relation of equal lengths on $\NS$ from $M\times M$ to $M$. A finite family of semialgebraic equations will allow this projection. We obtain one by putting all the length differences in a common Noetherian ring.
\begin{lemma}\label{lem:nash}
For every nontrivial $\gamma\in\Gamma$, the function
\[
 q_\gamma(\rho):=\exp(2h_\rho(\gamma))
\]
is real analytic on $M$. Its pullback to the determinant-one lifting space is Nash on each stratum of a fixed finite Nash stratification. The same stratification works for every $\gamma$.
\end{lemma}
\begin{proof}
Use the lifting locus and finite Nash stratification of Theorems~\ref{thm:lifting} and~\ref{thm:nash-tools}\,\ref{item:nash-stratify}. Represent a lift by a matrix tuple $u$, and let $A_\gamma(u)$ be the word matrix. Entries of $A_\gamma(u)$ and $A_\gamma(u)^{-1}$ are polynomial on the determinant-one representation variety. The characteristic polynomial of $A_\gamma(u)^2$ has polynomial coefficients. Its $n$ roots are distinct, positive and ordered as
$z_1(u)>\cdots>z_n(u)>0$, where $z_i(u)=\mu_i(u(\gamma))^2$. The system consisting of the characteristic equations together with these strict inequalities defines the graphs of $z_i$ uniquely and semialgebraically. Because the roots are simple, the analytic implicit-function theorem gives locally real-analytic roots; their ordering glues the branches. Thus $z_1/z_n=q_\gamma$ is semialgebraic and real analytic on each Nash stratum. Replacing $A_\gamma$ by $-A_\gamma$ does not affect its square, so the argument also covers even $n$ and all lifts.
\end{proof}

\begin{theorem}\label{thm:finite}
For any family $\mathscr D$ of nontrivial free homotopy classes there is a finite subfamily $\mathscr D_0\subset\mathscr D$ such that, for all $\rho,\sigma\in M$,
\[
 h_\rho(\gamma)=h_\sigma(\gamma)\ (\gamma\in\mathscr D)
 \quad\Longleftrightarrow\quad
 h_\rho(\gamma)=h_\sigma(\gamma)\ (\gamma\in\mathscr D_0).
\]
\end{theorem}
\begin{proof}
Let $\widetilde R$ be a semialgebraic matrix lifting locus mapping onto $M$, and fix a finite stratification $\widetilde R=\coprod_{i=1}^s M_i$ by affine Nash manifolds. Set
\[
 \mathcal A=\prod_{i,j=1}^s\mathcal N(M_i\times M_j),
\]
a finite product of Noetherian Nash rings by Theorem~\ref{thm:nash-tools}\,\ref{item:nash-ring}. For each $\gamma\in\mathscr D$ let $f_\gamma\in\mathcal A$ be the function whose $(i,j)$-coordinate at $(u,v)$ equals $q_\gamma(u)-q_\gamma(v)$. Let $I$ be the ideal generated by all $f_\gamma$. Noetherianity supplies finitely many generators of $I$, and expressing each as a finite $\mathcal A$-linear combination of the original $f_\gamma$ yields a finite $\mathscr D_0$ with $I=(f_\gamma:\gamma\in\mathscr D_0)$. Evaluation at every pair of lifts is a ring homomorphism. Consequently vanishing of those finitely many differences forces every $f_\gamma$ to vanish. Because the exponential is injective, equality of $q_\gamma$ is equality of the Hilbert lengths. The converse is immediate.
\end{proof}

\begin{definition}\label{def:bad}
Write $\rho\sim\sigma$ if $h_\rho(\alpha)=h_\sigma(\alpha)$ for every $\alpha\in\NS$. A \emph{bad pair} is a pair $(\rho,\sigma)$ with $\rho\sim\sigma$ but $\sigma\notin\{\rho,\rho^\vee\}$. The \emph{bad locus} is
\[
 \mathcal B=\{\rho\in M:\text{there is a bad pair }(\rho,\sigma)\}.
\]
\end{definition}
\begin{lemma}\label{lem:badsemialg}
The bad locus $\mathcal B$ is semialgebraic (in the semialgebraic character-space structure of $M$). If $\mathcal B$ has empty interior, then its closure has empty interior.
\end{lemma}
\begin{proof}
By Theorem~\ref{thm:finite}, $\rho\sim\sigma$ is given on lifting tuples by finitely many semialgebraic equations $q_\alpha(u)=q_\alpha(v)$. For fixed surface generators $s$, projective conjugacy is the existence of an invertible matrix $P$ and central scalars $\eps_s$ with $\eps_s^n=1$ such that $P u(s)=\eps_s v(s)P$ for each $s$. Replacing $v(s)$ by $v(s)^{-T}$ gives the contragredient condition. These conditions and their complements are semialgebraic by Theorem~\ref{thm:nash-tools}\,\ref{item:semialgebraic}. Intersecting the length relation with the two complements and projecting to the first character gives $\mathcal B$, since the quotient map on the irreducible Hitchin locus is semialgebraic by Theorem~\ref{thm:lifting}. Finally, Theorem~\ref{thm:nash-tools}\,\ref{item:semialgebraic} gives equality of the dimensions of a semialgebraic set and its closure. In the $d$-manifold $M$, this dimension is less than $d$ precisely when the set has empty interior.
\end{proof}

\section{Positive twist asymptotics and the joint algebraic torus}\label{sec:torus}
\subsection{Total transversality and principal minors}
Choose $\alpha,\beta\in\NS$ meeting once and choose, temporarily, positive-spectrum lifts
\[
 A=\rho(\alpha)=\diag(\lambda_1,\ldots,\lambda_n),\qquad B=\rho(\beta),
 \qquad \lambda_1>\cdots>\lambda_n>0.
\]
The ordered eigenbasis of $A$ is determined up to individual nonzero rescalings. Every principal minor of $B$ is invariant under such diagonal changes of basis.

\begin{lemma}\label{lem:principal}
For every $\rho\in M$ and every $I\subset\{1,\ldots,n\}$, the principal minors
\[
 \det B_{I,I}>0,\qquad \det(B^{-1})_{I,I}>0.
\]
In particular $b_{ii}>0$ and $(B^{-1})_{ii}>0$ for every $i$.
\end{lemma}
\begin{proof}
The columns of $B$ form an eigenbasis of $BAB^{-1}$. Lemma~\ref{lem:curvegraph} gives disjoint axes for $\alpha$ and $\beta\alpha\beta^{-1}$. By Theorem~\ref{thm:transverse-bases}, the $k$ columns indexed by $J$, together with the standard basis vectors indexed by $I^c$, form a basis whenever $|I|=|J|=k$. Its determinant is $\pm\det B_{I,J}$. In particular every principal minor is nonzero.

Each principal minor depends continuously on the character: rescaling the eigenvectors conjugates $B$ by a diagonal matrix and preserves the minor. Its sign is therefore constant on connected $M$. We compute it at a principal Fuchsian point.

For a Fuchsian structure containing the given intersection-one pair, the positive lift $B_2$ of $\beta$ in an eigenbasis of $\alpha$ can be arranged to have
\[
 B_2=\begin{pmatrix}a&b\\c&d\end{pmatrix},\qquad
 a,b,c,d>0,\quad ad-bc=1.
\]
Indeed, write $A_2=\diag(r,r^{-1})$, with $r>1$. The Fricke condition for the one-holed torus bounded by the commutator gives $\tr([A_2,B_2])=2-(r-r^{-1})^2bc<-2$~\cite{GoldmanFricke}. Thus $bc>0$ and $ad=1+bc>0$. The positive trace of $B_2$ gives $a,d>0$, and changing the sign of one basis vector if needed makes $b,c>0$. Write the Gauss decomposition
\[
 B_2=\begin{pmatrix}1&0\\c/a&1\end{pmatrix}
 \begin{pmatrix}a&0\\0&a^{-1}\end{pmatrix}
 \begin{pmatrix}1&b/a\\0&1\end{pmatrix}.
\]
In the ordered monomial basis of $\operatorname{Sym}^{n-1}\RR^2$, the symmetric powers of the two unipotent factors have nonnegative minors. To see this, each factor acts as $\exp(N)$ for a strictly upper or lower bidiagonal $N$ with nonnegative entries. Every minor of $I+N/k$ is nonnegative, and Cauchy--Binet gives the same conclusion for $(I+N/k)^k$ and its limit. The middle factor acts diagonally with positive entries. In Cauchy--Binet for the $I,I$ minor of the product, the term using $I$ at both intermediate stages is strictly positive, since the two triangular principal minors are one. This proves positivity at the Fuchsian point, hence throughout $M$. Finally, the complementary minor identity gives $\det(B^{-1})_{I,I}=\det B_{I^c,I^c}/\det B>0$.
\end{proof}

\subsection{Centralizer twists and their spectral slopes}
Use the twist $E_{\alpha,C}\rho$ from Definition~\ref{def:centralizer-twist}. Its inverse inserts $C^{-1}$. For $s\in H$, write
\[
 C(s)=\diag(e^{s_1},\ldots,e^{s_n}).
\]
Along the line $s=tv$, the matrices $BC(tv)$ and $C(tv)B$ are conjugate. We use the latter to compute the spectrum of $\beta$.

In particular $C=A^k$ gives an integral Dehn twist about $\alpha$. Any neighbor of $\alpha$ may serve as the crossing stable letter after a compatible choice of marking.

A general $v$ can favor any group of eigenspaces of $A$. Passing to the $j$th exterior power detects the sum of the $j$ largest entries, even when some entries are equal.

\begin{lemma}\label{lem:width}
For $\alpha,\beta$ intersecting once and arbitrary $v\in H$,
\begin{equation}\label{eq:wedge-slopes}
 \lim_{t\to+\infty}\frac1t\sum_{i=1}^j\log\mu_i(C(tv)B)
 =\sum_{i=1}^j \sort(v)_i\qquad(1\le j\le n),
\end{equation}
where $\sort(v)$ lists the coordinates of $v$ in nonincreasing order. In particular,
\begin{equation}\label{eq:width-slopes}
 \lim_{t\to+\infty}\frac{h(C(tv)B)}t=\max_i v_i-\min_i v_i.
\end{equation}
If the coordinates of $v$ are pairwise distinct and $I_j$ is the set of positions of the $j$ largest coordinates, then the sharper expansion is
\begin{equation}\label{eq:wedge-constant}
 \sum_{i=1}^j\log\mu_i(C(tv)B)
 =t\sum_{i\in I_j}v_i+\log\det B_{I_j,I_j}+o(1).
\end{equation}
\end{lemma}
\begin{proof}
The deformed matrices remain Hitchin matrices by Definition~\ref{def:centralizer-twist}. Their eigenvalues remain positive along the path, since they are real, simple and nonzero by Theorem~\ref{thm:standard-hitchin}, and positive at $t=0$. The eigenvalues of each exterior power are products of positive eigenvalues and are therefore positive as well. The exterior-power trace is explicitly
\begin{equation}\label{eq:exp-trace}
 \tr\bigl(\bigwedge^j(C(tv)B)\bigr)
 =\sum_{|I|=j}e^{t\sum_{i\in I}v_i}\det B_{I,I}.
\end{equation}
All the coefficients are strictly positive by Lemma~\ref{lem:principal}. If $N_j=\binom nj$ and $\Lambda_j(t)$ is the largest eigenvalue of $\bigwedge^j(C(tv)B)$, positivity gives
\[
 \Lambda_j(t)\le\tr\bigl(\bigwedge^j(C(tv)B)\bigr)\le N_j\Lambda_j(t).
\]
The logarithm of the sum in~\eqref{eq:exp-trace}, divided by $t$, tends to its largest exponent. Positive coefficients prevent cancellation when maxima coincide. The two trace bounds yield~\eqref{eq:wedge-slopes}. Subtracting consecutive partial sums gives the individual slopes and hence~\eqref{eq:width-slopes}.

For distinct $v_i$, divide $\bigwedge^j(C(tv)B)$ by $\exp(t\sum_{i\in I_j}v_i)$. In the exterior basis indexed by $j$-subsets, only row $I_j$ survives in the limit. Its diagonal entry $\det B_{I_j,I_j}>0$ is the sole nonzero eigenvalue of the limiting matrix. Continuity of the spectral radius gives \eqref{eq:wedge-constant}.
\end{proof}

\subsection{Nash identity on a joint Zariski closure}

Simultaneous integral twists about $\alpha$ impose the mixed character relations of Section~\ref{subsec:characters}. To propagate a length identity from the integral powers to their joint algebraic closure, we use the algebraicity of the spectral ratio.
\begin{lemma}\label{lem:nashzeros}
Let $T$ be a connected split real algebraic torus and $T^+$ its positive real identity component. If a Nash function $f:T^+\to\RR$ vanishes on a subset Zariski dense in $T$, then $f$ vanishes on $T^+$.
\end{lemma}
\begin{proof}
Suppose $f\not\equiv0$. By Theorem~\ref{thm:nash-tools}\,\ref{item:nash-ring}, it is algebraic over $\RR(T)$, and its minimal polynomial has nonzero constant term. Clearing denominators gives $P\in\RR[T][Y]$ with $P(t,0)\not\equiv0$. The identity $P(t,f(t))=0$ extends across the zero set of the denominators by analyticity on connected $T^+$. Thus each zero of $f$ lies in the proper algebraic zero set of $P(t,0)$, contradicting Zariski density.
\end{proof}

\begin{proposition}\label{prop:joint}
Suppose $\rho\sim\sigma$, fix $\alpha\in\NS$, and diagonalize its positive-spectrum matrices on the two sides:
\[
 A=\diag(e^{x_1},\ldots,e^{x_n}),\qquad
 \widehat A=\diag(e^{y_1},\ldots,e^{y_n}).
\]
Let
\begin{equation}\label{eq:joint-torus}
 T=\overline{\{(A^k,\widehat A^k):k\in\ZZ\}}^{\mathrm{Zar}}
 \subset (\mathbb G_m^{n-1})\times(\mathbb G_m^{n-1})
\end{equation}
be the Zariski closure in the determinant-one diagonal tori. Then:
\begin{enumerate}[label=(\roman*)]
 \item $T$ is a connected split algebraic torus and, for every $(C,D)\in T^+$,
 \begin{equation}\label{eq:matched}
 E_{\alpha,C}\rho\sim E_{\alpha,D}\sigma.
 \end{equation}
 \item Each projection of $T$ to the two factors has zero-dimensional Lie kernel; the dimensions of $T$ and of both projected cyclic closures coincide.
 \item If $(\rho,\sigma)$ is a bad pair, every pair in \eqref{eq:matched} is also bad.
\end{enumerate}
\end{proposition}
\begin{proof}
Apply Lemma~\ref{lem:cyclic-torus} to $a=(A,\widehat A)$. It gives the mixed character equations for $T$ and shows that $T$ is connected and split.

For each $\delta\in\NS$, consider
\[
 f_\delta(C,D)=q_\delta(E_{\alpha,C}\rho)-q_\delta(E_{\alpha,D}\sigma).
\]
Fix lifts of the two representations to $\SL_n(\RR)$. The torus factors centralize the lifted boundary matrices for either choice of sign, so insertion at the stable letter gives lifts throughout $T^+$. Each word matrix has Laurent-polynomial entries in the parameters. As in the proof of Lemma~\ref{lem:nash}, the ordered simple roots of the characteristic polynomial of each squared word matrix give globally analytic semialgebraic branches on $T^+$. Their extreme ratio is Nash and independent of lift signs. At $(A^k,\widehat A^k)$ both representations undergo the same Dehn twist, which permutes $\NS$. Therefore $f_\delta$ vanishes at every such power. Lemma~\ref{lem:nashzeros} gives $f_\delta=0$ on $T^+$ for each $\delta$, proving (i).

Suppose the Lie kernel of the projection to the second factor were nonzero. It would contain a one-parameter subgroup
$\bigl(C(tv),I\bigr)\in T^+$ with $0\ne v\in H$. Choose $\beta$ meeting $\alpha$ once. Part (i) would keep the Hilbert length of $\beta$ on the first side equal to the fixed length on the second side for all $t$. But Lemma~\ref{lem:width} gives positive linear growth, of rate $\max v_i-\min v_i>0$, on the first side. This is a contradiction. The first-factor kernel is handled symmetrically. For each projection the algebraic image is a subtorus, hence closed, and contains all powers of the corresponding generator. Conversely, every character relation on that generator pulls back to a relation on $T$. The image is thus exactly the individual cyclic closure. Together with injectivity of the differential, this proves (ii).

For (iii), suppose $P$ conjugates the second twisted character to the first. The two positive representatives of the fixed boundary holonomy agree under $P$, since the possible scalar is positive and has $n$th power one. Thus $P\widehat A P^{-1}=A$. The closed condition $PDP^{-1}=C$ holds on all simultaneous powers and hence on $T$. In the projective group, the stable-letter equality gives
\[
 P\widehat B P^{-1}\,C
     = P(\widehat B D)P^{-1}=BC .
\]
Cancelling $C$ gives the original stable-letter equality. The cut-subgroup holonomies were fixed throughout, so $P$ conjugates the original representations.

For a conjugacy with the dual character, the same argument starts with $P\widehat A^{-T}P^{-1}=A$ and extends $PD^{-T}P^{-1}=C$ from powers to $T$. Since $(\widehat B D)^{-T}=\widehat B^{-T}D^{-T}$, the inserted factor is again on the right and cancels. Either conjugacy would contradict the hypothesis that the original pair is bad.
\end{proof}

\begin{remark}
In logarithmic coordinates, each projection on positive components is a linear isomorphism onto the logarithm of its image. Thus every direction in the individual cyclic closure has a unique matched direction on the other side.
\end{remark}

\section{Full-rank spectra and generic simple rigidity}\label{sec:generic}
When the logarithmic twist directions fill $H$, part~(ii) of Proposition~\ref{prop:joint} gives a linear matching map on $H$. The growth of a crossing curve forces this map to preserve the width norm.
We use the rational rank and nonresonance of Definition~\ref{def:rational-rank}.

\begin{lemma}\label{lem:width-isom}
Let $n\ge3$ and $H=\{v:\sum v_i=0\}$. If a linear automorphism $F:H\to H$ satisfies
\[
 \max_i(Fv)_i-\min_i(Fv)_i=\max_i v_i-\min_i v_i
 \qquad(v\in H),
\]
then $F$ is a coordinate permutation, or a coordinate permutation followed by multiplication by $-1$.
\end{lemma}
\begin{proof}
The width norm is $w(v)=\max_{i\ne j}(e_i-e_j)\cdot v$. Its dual unit ball is the type-$A_{n-1}$ root polytope
\[
 P=\operatorname{conv}\{e_i-e_j:i\ne j\}\subset H.
\]
Each root $e_i-e_j$ is the unique maximizer on $P$ of the functional $u\mapsto(e_i-e_j)\cdot u$. Hence the roots are precisely the vertices, and $F^T$, which preserves $P$, permutes them.

Join two distinct roots if their difference is again a root. Writing a root as $e_i-e_j$ shows directly that adjacency holds exactly when two roots share their positive index or their negative index. The maximal cliques are therefore the $n$ outgoing stars $R_i^+=\{e_i-e_j:j\ne i\}$ and the $n$ incoming stars $R_j^-=\{e_i-e_j:i\ne j\}$; this also holds when $n=3$, when maximal cliques are edges. Stars of the same type are disjoint. A positive and a negative star meet in a single root unless they have the same index, in which case they are disjoint. Their intersection graph is the connected bipartite graph $K_{n,n}$ with one matching deleted. Thus any automorphism of the root set induced by a linear map either preserves both classes of stars or exchanges the two classes; it must preserve the missing matching. It follows that for a single permutation $\pi\in S_n$ it has the form
\[
 e_i-e_j\mapsto e_{\pi(i)}-e_{\pi(j)}
 \quad\text{or}\quad e_i-e_j\mapsto-\bigl(e_{\pi(i)}-e_{\pi(j)}\bigr).
\]
Since the roots span $H$, the same formula holds for the linear map on $H$. Transposing once more proves the assertion for $F$.
\end{proof}

\begin{lemma}\label{lem:single-recovery}
Suppose $\rho\sim\sigma$ and $\alpha\in\NS$ has nonresonant spectrum for $\rho$. Then the ordered logarithmic spectrum of $\sigma(\alpha)$ equals that of $\rho(\alpha)$ or its reversed negative.
\end{lemma}
\begin{proof}
By Definition~\ref{def:rational-rank}, nonresonance of $x=x_\rho(\alpha)$ means $U_x=H$. Lemma~\ref{lem:cyclic-torus} therefore makes the first projection of $T$ the full diagonal torus. Proposition~\ref{prop:joint}(ii) gives dimension $n-1$ for $T$ and for its second projection, so the latter is full as well.

Let $p_1,p_2$ be the two projections on logarithmic Lie algebras. Both are isomorphisms from $\log T^+$ onto $H$, so the matching map is $F=p_2p_1^{-1}$. The cyclic generator gives $(x,y)\in\log T^+$, where $y=x_\sigma(\alpha)$, and hence $Fx=y$. For a crossing curve $\beta$, Proposition~\ref{prop:joint} gives, in the respective eigenbases,
\[
 h(C(tv)B)=h(C(tFv)\widehat B)\qquad(v\in H,\ t\in\RR).
\]
Dividing by $t$ and applying \eqref{eq:width-slopes} yields $w(v)=w(Fv)$ for every $v\in H$. Lemma~\ref{lem:width-isom} now gives $F=\pm P$ for a coordinate permutation $P$. A permutation taking the strictly decreasing $x$ to the strictly decreasing $y$ must leave the order fixed. A permutation taking $-x$ to $y$ must reverse it. Consequently
\[
 y=x\qquad\text{or}\qquad y=(-x_n,\ldots,-x_1).
\]
\end{proof}

\begin{lemma}\label{lem:sync}
Assume $\rho\sim\sigma$, and assume the spectrum $x_\rho(\delta)$ is nonresonant for \emph{every} $\delta\in\NS$. Then either the largest logarithmic eigenvalues of $\rho$ and $\sigma$ agree on all oriented nonseparating simple curves, or those of $\rho$ and $\sigma^\vee$ agree on all such curves.
\end{lemma}
\begin{proof}
Lemma~\ref{lem:single-recovery} supplies, for each unoriented simple $\delta$, a binary choice between the complete direct and dual spectrum. Choose an initial curve $\alpha$ and, if necessary, replace $\sigma$ by $\sigma^\vee$ so that the two spectra agree directly there. Let
\[
 A=\diag(\lambda_1,\ldots,\lambda_n)
\]
be the common ordered positive matrix for $\alpha$, in separately chosen eigenbases on the two representations.

Set $x_i=\log\lambda_i$. Expressing the two endpoints in terms of the gaps, using $\sum_i x_i=0$, gives
\begin{equation}\label{eq:asym-gap-relation}
 n(x_1+x_n)=\sum_{j=1}^{n-1}(n-2j)g_j(x).
\end{equation}
For $n\ge3$ the coefficients on the right are not all zero. Nonresonance therefore gives $x_1\ne-x_n$, which distinguishes the two spectral choices on long twists.

Orient a neighbor $\beta$ so that the twists are represented by $\delta_k=\alpha^k\beta$, and write $B,\widehat B$ for its positive-spectrum matrices. Each $\delta_k$ is simple and nonseparating, so Lemma~\ref{lem:single-recovery} applies to it. By \eqref{eq:wedge-constant} with $v=x$ and $j=1$,
\begin{equation}\label{eq:dominant-eig}
 \log\mu_1(A^kB)=k\log\lambda_1+\log b_{11}+o(1),
\end{equation}
while \eqref{eq:wedge-slopes} and the determinant-one condition give $k^{-1}\log\mu_n(A^kB)\to x_n$. The same limits hold with $\widehat B$ in place of $B$.

If the dual spectral choice occurred for an unbounded sequence of positive $k$, the leading log-eigenvalue of $A^k\widehat B$ would equal the negative smallest log-eigenvalue of $A^kB$. Dividing by $k$ and taking the limit would give $\log\lambda_1=-\log\lambda_n$, contrary to nonresonance by \eqref{eq:asym-gap-relation}. Thus for all sufficiently large $k$ the complete spectra of $A^kB$ and $A^k\widehat B$ agree \emph{directly}.

By Lemma~\ref{lem:width} and its proof, the eigenvalues stay positive along both twist paths. Thus $A^kB$ and $A^k\widehat B$ have identical characteristic polynomials for every sufficiently large $k$. For the $j$th elementary symmetric coefficient, the exterior trace formula gives
\begin{equation}\label{eq:Vandermonde}
 e_j(A^kB)-e_j(A^k\widehat B)
 =\sum_{|I|=j}\left(\prod_{i\in I}\lambda_i\right)^k
 \bigl(\det B_{I,I}-\det\widehat B_{I,I}\bigr).
\end{equation}
Fix $j$ and denote the distinct bases in \eqref{eq:Vandermonde} by $b_1,\ldots,b_s$. Write $c_\ell$ for the combined minor difference at base $b_\ell$. If direct spectral agreement holds for $k\ge K$, taking $k=K,\ldots,K+s-1$ gives
\[
 \sum_{\ell=1}^s b_\ell^{\,i}(b_\ell^{\,K}c_\ell)=0
 \qquad(0\le i<s).
\]
The Vandermonde matrix is invertible and $b_\ell>0$, so each $c_\ell=0$. In particular $\sum_\ell c_\ell=0$, exactly the coefficient identity at $k=0$. Applying this to every $j$ gives the characteristic polynomial of the untwisted $B$ on both sides. Thus the complete spectra agree directly on $\beta$.

Reversing orientation applies $\iota$ to both spectra and preserves direct agreement. We may therefore repeat the argument along the connected graph of Lemma~\ref{lem:curvegraph}. The initial choice between $\sigma$ and $\sigma^\vee$ thus works for both orientations of every curve in $\NS$.
\end{proof}

\begin{proposition}\label{prop:generic}
The set
\[
 \mathcal V=\{\rho\in M:x_\rho(\alpha)\text{ is nonresonant for every }\alpha\in\NS\}
\]
is a dense $G_\delta$. For every $\rho\in\mathcal V$ and every $\sigma\in M$, the relation $\rho\sim\sigma$ implies $\sigma\in\{\rho,\rho^\vee\}$. In particular $\overline{\mathcal B}$ has empty interior and semialgebraic dimension less than $d$.
\end{proposition}
\begin{proof}
The classes $\NS$ are countable. For a fixed $\alpha$ and $0\ne z\in\ZZ^{n-1}$ the gap-relation function
\[
 \rho\longmapsto \sum_{j=1}^{n-1}z_jg_j(x_\rho(\alpha))
\]
is analytic, and is not identically zero by Proposition~\ref{prop:cuff-spectra}. Its zero set is closed with empty interior. Lemma~\ref{lem:analytic-avoidance} applied to all these gap-relation functions gives the asserted dense $G_\delta$.

For $\rho$ in that set, Lemma~\ref{lem:single-recovery} applies to every curve and Lemma~\ref{lem:sync} synchronizes the choices. Theorem~\ref{thm:spectral-rigidity} gives $\sigma=\rho$ or $\sigma=\rho^\vee$. Thus the bad locus is disjoint from a dense subset of $M$, and cannot contain an open set. Lemma~\ref{lem:badsemialg} then proves the assertion about its closure and dimension.
\end{proof}

\section{One nonresonant curve excludes a bad pair}\label{sec:single-full-rank}
The closure of $\mathcal B$ has empty interior by Proposition~\ref{prop:generic}. Starting from one nonresonant curve in $\mathcal B$, we will produce a basis of Hamiltonian directions whose successive flows send a dense set of parameters into $\mathcal B$. The inverse function theorem will then force its closure to have interior.

The use of simple trace Hamiltonian flows to generate local motion on the Hitchin component also appears in Audibert and Zshornack~\cite[Section~2]{AudibertZshornack}.

\begin{lemma}\label{lem:fullrank-propagate}
Suppose $\rho\in\mathcal B$ and $\alpha\in\NS$ has nonresonant spectrum at $\rho$. If $i(\alpha,\beta)=1$, then arbitrarily small positive-centralizer twists of $\rho$ about $\alpha$ remain in $\mathcal B$ and make $\beta$ nonresonant. They may simultaneously preserve nonresonance of any given finite collection of already nonresonant curves.
\end{lemma}
\begin{proof}
Choose $\sigma$ forming a bad pair with $\rho$. Nonresonance makes the first cyclic torus of $A=\rho(\alpha)$ equal to the full diagonal torus. Proposition~\ref{prop:joint}(ii) and the positive-component isomorphism therefore allow \emph{every} $C(s)=\diag(e^{s_1},\ldots,e^{s_n})$, $s\in H$, to be matched by a unique second-side $D_s$. Parts (i) and (iii) of the same proposition ensure that $\rho_s=E_{\alpha,C(s)}\rho$ remains in $\mathcal B$ for all $s\in H$.

Fix $0\ne z\in\ZZ^{n-1}$ and consider the analytic function
\[
 f_z(s)=\sum_{j=1}^{n-1}z_jg_j\bigl(x_{\rho_s}(\beta)\bigr).
\]
For $s=tv$ with pairwise distinct coordinates $v$, Lemma~\ref{lem:width} gives
\[
 \lim_{t\to+\infty}\frac{f_z(tv)}t
 =\sum_jz_j\bigl(\sort(v)_j-\sort(v)_{j+1}\bigr).
\]
By varying $v$ in the strictly decreasing chamber, the right side is a nonzero linear form for some $v$, because $z\ne0$. Hence $f_z$ is not identically zero. Its zero set is closed nowhere dense. For each previously nonresonant curve $\eta$, all the corresponding integer gap-relation functions are nonzero at $s=0$ and thus are likewise not identically zero. Lemma~\ref{lem:analytic-avoidance} supplies parameters in every neighborhood of $s=0$ for which $\beta$ and all the specified $\eta$ are simultaneously nonresonant.
\end{proof}

\begin{theorem}\label{thm:onecurve}
If $\rho\in M$ has a nonresonant spectrum on even one nonseparating simple curve, then no bad pair can have $\rho$ as its first component.
\end{theorem}
\begin{proof}
Assume the contrary, with $\rho\in\mathcal B$ and one nonresonant $\alpha$. By Proposition~\ref{prop:trace-span}, choose $d$ nonseparating simple curves $\eta_1,\ldots,\eta_d$ whose signed trace differentials at $\rho$ form a basis of $T_\rho^*M$. Their independence persists on some neighborhood $\mathcal O$ of $\rho$.

Join $\alpha$ to each $\eta_i$ by an intersection-one path. Follow these finitely many paths using Lemma~\ref{lem:fullrank-propagate} at each step, retaining every previously acquired nonresonant curve and staying inside $\mathcal O$. The simultaneous avoidance in that lemma matters here because rational independence need not be open. At the resulting $\rho'\in\mathcal B\cap\mathcal O$ all $\eta_i$ are nonresonant and their trace differentials remain independent.

Let $\Phi_i^t$ be the Hamiltonian flow of the trace of the positive-spectrum representative of $\eta_i$. Locally this trace differs from any chosen lifted trace by a fixed sign, which preserves independence of the differentials. At the current representation $\tau$, let $A_i$ be its positive-spectrum matrix for $\eta_i$. By Theorem~\ref{thm:goldman-twists}, the flow inserts
\[
 \exp\left(t\left(A_i-\frac{\tr A_i}{n}I\right)\right)
\]
in the positive centralizer. On a sufficiently small open cube $Q$ about $0$ in $\RR^d$, define
\begin{equation}\label{eq:flowbox}
 \Psi(t_1,\ldots,t_d)=\Phi_d^{t_d}\circ\cdots\circ\Phi_1^{t_1}(\rho').
\end{equation}
For $1\le i\le d$, put $\tau_{i-1}(t)=\Phi_{i-1}^{t_{i-1}}\circ\cdots\circ\Phi_1^{t_1}(\rho')$, with $\tau_0=\rho'$. A parameter is suitable for the $i$th twist precisely when
\[
 R_{i,z}(t)=\sum_{j=1}^{n-1}z_jg_j\bigl(x_{\tau_{i-1}(t)}(\eta_i)\bigr)\ne0
 \qquad\text{for every }0\ne z\in\ZZ^{n-1}.
\]
Each $R_{i,z}$ is analytic on $Q$ and nonzero at the origin. Lemma~\ref{lem:analytic-avoidance} gives a dense $G_\delta$ subset $Q^*$ where all these functions are nonzero. For each $t\in Q^*$, the curve used at step $i$ is nonresonant at the point reached by the preceding $i-1$ flows. Its entire positive centralizer is therefore available for a matched twist. Starting with a bad partner for $\rho'$, Proposition~\ref{prop:joint}(iii) supplies a bad partner at every successive step. Thus $\Psi(Q^*)\subset\mathcal B$, and continuity gives $\Psi(Q)\subset\overline{\mathcal B}$.

The columns of $D\Psi_0$ are the Hamiltonian vectors of the $d$ trace functions at $\rho'$. Their trace differentials form a cotangent basis; the symplectic form of Theorem~\ref{thm:symplectic} therefore makes their Hamiltonian vectors a tangent basis. The inverse function theorem therefore shows that $\Psi(Q)$ contains an open neighborhood of $\rho'$. This contradicts Proposition~\ref{prop:generic}, which asserts that $\overline{\mathcal B}$ has empty interior. Hence $\rho\notin\mathcal B$.
\end{proof}

\section{Maximal rational spectral rank}\label{sec:maxrank}
Recall $U_x$ from Definition~\ref{def:rational-rank} and the opposition-fixed subspace $H^{\mathrm{sd}}$ from Definition~\ref{def:spectral-notation}. The available logarithmic twist directions form $U_x$, whose dimension is the rational rank of the adjacent gaps.

Suppose, towards a contradiction, that $\mathcal B\ne\varnothing$. By Theorem~\ref{thm:onecurve}, every curve spectrum at every bad representation has rational rank at most $n-2$. All spectra have positive gaps and hence rank at least one. Therefore
\begin{equation}\label{eq:max-rank}
 r:=\max\{\dim U_{x_\rho(\alpha)}:\rho\in\mathcal B,\ \alpha\in\NS\}
 \quad\text{satisfies}\quad 1\le r\le n-2.
\end{equation}
The ranks in \eqref{eq:max-rank} form a nonempty finite set of integers, so some pair $(\rho,\alpha)$ attains $r$.

The maximum must include the representation as well as the curve. A matched twist changes $\rho$ to another point $\rho_s$ of $\mathcal B$, and it is the rank of a crossing curve at $\rho_s$ that must be bounded, for every $s$ in the twist space.

\begin{lemma}\label{lem:rankequal}
If $\rho\sim\sigma$, then $\dim U_{x_\rho(\alpha)}=\dim U_{x_\sigma(\alpha)}$ for every $\alpha\in\NS$.
\end{lemma}
\begin{proof}
Both projections of the joint cyclic torus $T$ from Proposition~\ref{prop:joint} are onto the individual cyclic Zariski closures, and both have zero Lie kernel. They therefore have the same Lie dimension. The logarithmic Lie algebras of the individual positive cyclic closures are precisely the rational spaces in \eqref{eq:min-rational-space}.
\end{proof}

\begin{lemma}\label{lem:sort-at-max}
Let $\rho\in\mathcal B$ and choose $\alpha\in\NS$ attaining the maximum $r$ in \eqref{eq:max-rank}. Put $U=U_{x_\rho(\alpha)}$. Then $U$ is a $\QQ$-defined $r$-dimensional subspace containing a strictly decreasing vector and
\begin{equation}\label{eq:sort-closure}
 \sort(v)\in U\qquad\text{for every }v\in U.
\end{equation}
If $\beta$ intersects $\alpha$ once, then arbitrarily small positive cyclic-centralizer twists of $\rho$ about $\alpha$ remain in $\mathcal B$ and make the spectrum of $\beta$ have rational rank exactly $r$.
\end{lemma}
\begin{proof}
The first assertions about $U$ follow directly from its definition. Choose a bad partner $\sigma$. The first-factor projection of the joint torus from Proposition~\ref{prop:joint} is onto the positive cyclic closure of $A=\rho(\alpha)$. Hence for every $s\in U$ there is a matching second-side twist, and
\[
 \rho_s=E_{\alpha,C(s)}\rho\in\mathcal B,
 \qquad C(s)=\diag(e^{s_1},\ldots,e^{s_n}).
\]
For a neighboring $\beta$, let $y(s)=x_{\rho_s}(\beta)\in\mathfrak a^+$. It is real analytic on the entire vector space $U$, by simple spectral analyticity and the HNN formula. Maximality of $r$ implies $\dim U_{y(s)}\le r$ for all $s$.

Each $U_{y(s)}$ lies in a rational $r$-plane in $H$. These planes form a countable family, so Lemma~\ref{lem:analytic-avoidance} gives one such plane $V$ containing the whole image. Consequently
\begin{equation}\label{eq:y-contained}
 y(U)\subset V.
\end{equation}

For $v\in U$, subtract consecutive exterior-power limits in \eqref{eq:wedge-slopes} along $s=tv$. This gives the full vector limit
\[
 \lim_{t\to\infty}\frac{y(tv)}t=\sort(v).
\]
The limit belongs to $V$ because $V$ is closed. In particular $V$ contains the relatively open set $U\cap\mathfrak a^+$, on which sorting is the identity. This set is nonempty and spans $U$, and both planes have dimension $r$. Hence $V=U$, proving $\sort(U)\subset U$ and $y(U)\subset U$.

Now let $Q\subsetneq U$ be any proper $\QQ$-defined subspace. If $y(U)\subset Q$, the same asymptotic reasoning gives $\sort(U)\subset Q$, and the nonempty strictly decreasing chamber in $U$ gives $U\subset Q$, a contradiction. Therefore the real-analytic set
$y^{-1}(Q)=\{s\in U:y(s)\in Q\}$ is closed and nowhere dense in $U$. The points of $U$ of rational rank less than $r$ form the union of its countably many proper rational subspaces $Q$. By the Baire category theorem, the complement of the union of their preimages $y^{-1}(Q)$ is dense in $U$. For every parameter $s$ in this complement, $\dim U_{y(s)}=r$. We can choose such $s$ arbitrarily close to zero while keeping the deformed representation in $\mathcal B$.
\end{proof}

\section{A dichotomy for rational sorting-invariant subspaces}\label{sec:classification}
Restrict the coordinate walls $v_i=v_j$ to a rational subspace $U$ containing a strictly decreasing vector. Several walls may restrict to the same hyperplane. Sorting invariance gives a reflection of $U$ across each such hyperplane, and rationality supplies a lattice preserved by the reflections. The differences of coordinate functionals then constrain the resulting crystallographic root system.

\begin{theorem}\label{thm:sorting}
Let $n\ge3$, and let $0\ne U\subset H$ be a $\QQ$-defined linear subspace. Suppose $U$ contains a vector with strictly decreasing coordinates and
$\sort(U)\subset U$. Then
\[
 U=H\qquad\text{or}\qquad U\subset H^{\mathrm{sd}}.
\]
\end{theorem}
\begin{proof}
\smallskip\noindent\textit{Step 1. The sorting symmetries form a finite crystallographic reflection group.}
For each $i<j$, the restriction to $U$ of the coordinate equality $x_i=x_j$ is a proper hyperplane, because $U$ has a vector with all coordinates distinct. Delete repeated hyperplanes and call the resulting central hyperplane arrangement $\mathscr A$. Let
\[
 W=\{P\in S_n:P(U)=U\}
\]
act orthogonally on $U$ by permuting coordinates. Its action is faithful: a nontrivial coordinate permutation cannot fix a vector with pairwise distinct coordinates.

Let $C=U\cap\mathfrak a^+$. For each chamber $D$ of the restricted arrangement, a fixed permutation $P_D$ sorts every vector in $D$. Since $D$ spans $U$ and $P_D(D)\subset U$, we have $P_D(U)=U$. Such a permutation preserves the restricted arrangement and therefore sends $D$ onto the chamber $C$ containing $P_D(D)$. The stabilizer of $C$ is trivial, since only the identity permutation takes a strictly decreasing vector to another strictly decreasing vector. Hence $W$ acts simply transitively on chambers.

Suppose two chambers $D_1,D_2$ share a wall in a hyperplane $K\in\mathscr A$. Sorting is continuous, so $P_{D_1}v=P_{D_2}v$ on an open part of their common wall. Therefore
$s=P_{D_2}^{-1}P_{D_1}$ fixes that open part, hence fixes its linear span $K$ pointwise. It takes $D_1$ onto $D_2$ because both sorting permutations take their respective chambers onto $C$. On $U$ it is therefore the orthogonal reflection across $K$. This conclusion also covers a wall on which several coordinate equalities coincide: the permutation may interchange several pairs of coordinates, but its fixed space in $U$ has codimension one. To see generation, join $C$ to $wC$ by a path crossing one wall at a time. The product of the successive wall reflections carries $C$ to $wC$. Its action agrees with $w$ because the chamber stabilizer is trivial.

Conversely, a reflection in $W$ cannot have a mirror missing from $\mathscr A$. Otherwise a generic point of its mirror would have pairwise distinct coordinates, yet be fixed by a nontrivial coordinate permutation. Thus the reflecting hyperplanes of $W$ are exactly $\mathscr A$. Their normal directions span $U$: any $u\in U$ orthogonal to every normal has all equal coordinates, hence vanishes because $\sum_i u_i=0$.

The lattice $L=U\cap\ZZ^n$ has rank $\dim U$ and is $W$-invariant. For a reflection $s$ with mirror $K$, its normal line in $U$ is the $(-1)$-eigenspace of $s$. Since $s$ preserves $L$, this line is rational and meets $L$ in a rank-one lattice. Take both primitive generators $\pm a$ of each such lattice and denote their union by $R$. The group $W$ permutes the mirrors and preserves primitivity, hence preserves $R$. The normals span $U$. For $a,b\in R$,
\begin{equation}\label{eq:crystal}
 b-s_ab=\frac{2\langle b,a\rangle}{\langle a,a\rangle}a\in L\cap\RR a=\ZZ a.
\end{equation}
Thus all Cartan coefficients are integral. Each root line has precisely two opposite roots, so $R$ is a reduced crystallographic root system. Its root reflections generate $W$.

\smallskip\noindent\textit{Step 2. The root system is irreducible.}
Identify each coordinate functional $\ell_i(u)=u_i$ with its representing vector in $U$ and put $\Omega=\{\ell_1,\ldots,\ell_n\}$. We call these vectors weights. They are distinct because they take distinct values on a strictly decreasing vector. They span $U$ because their common kernel is zero, and $\sum_i\ell_i=0$ because $U\subset H$. The group $W$ permutes $\Omega$. For $i\ne j$, $\ell_i-\ell_j$ is a nonzero normal to the mirror $U\cap\{x_i=x_j\}$. Thus every difference of distinct weights is parallel to a root.

Suppose $R$ has at least two irreducible factors. If a weight $\lambda$ has nonzero projections to two factors, in each choose a root reflection $s_i$ moving that projection. Such a reflection exists because the roots span the factor. Then $\lambda-s_1s_2\lambda$ has nonzero components in both factors, although every root lies in just one. This contradicts the weight-difference property. Each nonzero weight therefore lies in a single factor. Since the weights span $U$, two of them must lie in different factors, and their difference gives the same contradiction.

\smallskip\noindent\textit{Step 3. Classification when the Weyl group does not contain $-I$.}
By Theorem~\ref{thm:root-classification}, the types whose Weyl groups fail to contain $-I$ are precisely $A_q$ ($q\ge2$), $D_q$ for odd $q\ge5$, and $E_6$. We show that the first forces $U=H$ and the remaining two are impossible under our weight conditions.

\emph{Type $A_q$.} Put $m=q+1$. In the standard model $U\cong\{(a_1,\ldots,a_m):\sum a_i=0\}$ the Weyl group is $S_m$, and the root directions are $e_i-e_j$. Take a nonzero $\lambda=(a_1,\ldots,a_m)\in\Omega$. Since $w\lambda\in\Omega$, the difference $\lambda-w\lambda$ must be parallel to a root for every $w\in S_m$ with $w\lambda\ne\lambda$. If three coordinate values were distinct, cyclically permuting those three positions would give a difference with exactly three nonzero coordinates, not a root direction. Thus $\lambda$ has at most two coordinate values. If each value appeared at least twice, the product of two disjoint transpositions interchanging unlike values would give a difference with four nonzero coordinates, again impossible. Therefore one value occurs once and the other $m-1$ times. Since the coordinate sum is zero,
\begin{equation}\label{eq:A-weights}
 \lambda=c\omega_i,
 \qquad \omega_i=e_i-\tfrac1m(1,\ldots,1),\quad c\ne0.
\end{equation}
Its $W$-orbit consists of the $m$ weights $c\omega_1,\ldots,c\omega_m$. There can be no zero weight in $\Omega$, because its difference from $c\omega_i$ has all $m$ coordinates nonzero and is not a root direction ($m\ge3$). There can be no second orbit of a different scale $c'$: for the same index $i$, $(c-c')\omega_i$ is not a root direction if $c\ne c'$. Thus $\Omega$ is exactly the orbit in \eqref{eq:A-weights}. It follows that $n=m$ and
$\dim U=m-1=n-1=\dim H$, so $U=H$.

\emph{Type $D_q$, with odd $q\ge5$.} In the standard Euclidean model, roots have directions $\pm e_i\pm e_j$ and the Weyl group contains every permutation together with changes of sign in an even number of coordinates. Let $\lambda=(a_1,\ldots,a_q)\in\Omega$ be nonzero. If one coordinate is zero and another is nonzero, change the signs in those two positions; $\lambda-w\lambda$ has exactly one nonzero coordinate, contrary to the root directions. If all coordinates are nonzero, change signs in any four positions; the difference has four nonzero coordinates and again is not a root direction. These exhaust the possibilities, so no nonzero weight can exist. This contradicts the fact that $\Omega$ spans $U$.

\emph{Type $E_6$.} We use a standard orthogonal model $\RR^5\oplus\RR$ for $E_6$. Its roots with last coordinate zero are the forty roots $(\pm e_i\pm e_j,0)$ for $1\le i<j\le5$ of a $D_5$ subsystem; the other thirty-two roots have nonzero last coordinate and are
\begin{equation}\label{eq:E6-roots}
 \frac12(\eps_1,\ldots,\eps_5,\sqrt3\eps_6),\qquad
 \eps_i\in\{\pm1\},\quad \prod_{i=1}^{5}\eps_i=\eps_6.
\end{equation}
In particular, the roots in $\RR^5\oplus\{0\}$ form exactly $D_5$~\cite[Lecture 23, Section 23.6]{Etingof}. For a weight $\lambda=(a,b)$ and $w\in W(D_5)$, the difference $\lambda-w\lambda=(a-wa,0)$, whenever nonzero, must therefore have a $D_5$ root direction. The even sign changes used in the preceding paragraph force $a=0$. This would put all weights on the last coordinate axis, contrary to their spanning $U$.

\smallskip\noindent\textit{Step 4. The remaining Weyl groups impose spectral self-duality.}
All remaining irreducible crystallographic Weyl groups contain $-I$ in their natural reflection representation by Theorem~\ref{thm:root-classification}. Since $W$ acts by coordinate permutations on $U$, there is a permutation $P\in S_n$ whose restriction to $U$ is $-I$.

For every strictly decreasing $u\in U$, its coordinate multiset is unchanged by $P$, but $Pu=-u$. Thus the ordered coordinates of $u$ must pair as $u_i=-u_{n+1-i}$. These are linear equations holding on the nonempty relatively open set $U\cap\mathfrak a^+$; hence they hold identically on $U$. Therefore $U\subset H^{\mathrm{sd}}$, proving the theorem.
\end{proof}

\begin{remark}\label{rem:rational}
The regular pentagon illustrates the role of the lattice. Let $p_1,\ldots,p_5$ be its centered vertices, labelled in decreasing order of their projections onto a generic direction. The vectors $(\langle u,p_i\rangle)_{i=1}^5$, for $u\in\RR^2$, form a plane in $H$. Projections of two vertices coincide on their perpendicular bisector. These bisectors are the five reflection axes of the pentagon. Its dihedral group takes each chamber to the labelled decreasing chamber and permutes the five coordinates, so the plane is closed under sorting. A generic projection has no zero coordinate, whereas every vector of $H^{\mathrm{sd}}$ in dimension five has middle coordinate zero. The plane is irrational because the rotation of order five acts on it and a primitive fifth root of unity has degree four over $\QQ$.
\end{remark}

\section{Proof of the main rigidity theorem}\label{sec:mainproof}
Theorem~\ref{thm:sorting} controls a curve at which the rank is maximal. To recover the spectrum of a fixed curve of lower rank at the same character, we make it maximal by successive small twists and pass to a limit.
\begin{lemma}\label{lem:spread}
Assume $\mathcal B\ne\varnothing$ and let $r$ be the maximum in \eqref{eq:max-rank}. If $\rho\in\mathcal B$ attains $r$ on some $\alpha\in\NS$, then
\begin{equation}\label{eq:global-selfdual-spectrum}
 x_\rho(\delta)\in H^{\mathrm{sd}}
 \qquad\text{for every }\delta\in\NS.
\end{equation}
\end{lemma}
\begin{proof}
Let a curve attain rank $r$ at any bad representation. Its rational spectral space is closed under sorting by Lemma~\ref{lem:sort-at-max}. Its dimension $r\le n-2$ excludes $H$, so Theorem~\ref{thm:sorting} places the space in $H^{\mathrm{sd}}$. It remains to reach curves that may have smaller rank at $\rho$.

Now fix an arbitrary $\delta\in\NS$. Connect the original $\alpha$ to $\delta$ by a finite intersection-one path
$\alpha=\alpha_0,\alpha_1,\ldots,\alpha_k=\delta$ (Lemma~\ref{lem:curvegraph}). Fix an open neighborhood $\mathcal O$ of $\rho$ and start at $\rho_0=\rho$. If $\rho_j\in\mathcal B\cap\mathcal O$ attains rank $r$ on $\alpha_j$, Lemma~\ref{lem:sort-at-max} supplies arbitrarily small matched twists about $\alpha_j$ for which $\alpha_{j+1}$ has rank $r$. Choose one with $\rho_{j+1}\in\mathcal O$, using openness at the current point. Each step requires maximal rank only on the current twist curve. After finitely many steps $\delta$ has maximal rank at a bad point $\rho_k\in\mathcal O$, so $x_{\rho_k}(\delta)\in H^{\mathrm{sd}}$.

Taking a sequence of neighborhoods shrinking to $\rho$ gives $x_\rho(\delta)\in H^{\mathrm{sd}}$ by continuity and closedness. The argument applies to each fixed $\delta\in\NS$.
\end{proof}

\begin{proof}[Proof of Theorem~\ref{thm:main}]
The reverse implication is automatic: an element and its inverse transpose have reciprocal eigenvalues in reverse order and thus identical Hilbert lengths.

Suppose the forward implication fails. Then $\mathcal B\ne\varnothing$. Choose $\rho\in\mathcal B$ and $\alpha\in\NS$ attaining the maximal rational rank $r$. Select $\sigma$ such that $(\rho,\sigma)$ is a bad pair. Lemma~\ref{lem:rankequal} implies that $\sigma$ attains the same rank $r$ on the same curve $\alpha$. The pair relation is symmetric, so $\sigma\in\mathcal B$ as well. Lemma~\ref{lem:spread} applies separately to both representations and shows that for every $\delta\in\NS$,
\[
 x_{\rho,i}(\delta)=-x_{\rho,n+1-i}(\delta),\qquad
 x_{\sigma,i}(\delta)=-x_{\sigma,n+1-i}(\delta).
\]
In particular each of these ordered spectra is symmetric about zero. Its Hilbert length is twice its largest logarithmic eigenvalue. The assumed Hilbert equality therefore becomes
\[
 \log\mu_1(\rho(\delta))=\tfrac12h_\rho(\delta)
 =\tfrac12h_\sigma(\delta)=\log\mu_1(\sigma(\delta))
 \qquad(\delta\in\NS).
\]
The equality holds in both orientations because each ordered spectrum is fixed by $\iota$. Theorem~\ref{thm:spectral-rigidity} now gives $\rho=\sigma$, contradicting the choice of a bad pair.

The assertion for all simple curves follows by restriction to $\NS$ in the forward direction and by invariance of Hilbert length under contragredience in the reverse direction.
\end{proof}

\section{Rigidity on a Schottky orbit}\label{sec:schottky}

Fix a nonseparating simple closed curve $\alpha_0$ on $S$. We build a Schottky subgroup by successively adjoining mapping classes. At each step the image of $\alpha_0$ under the new generator distinguishes two characters that all earlier tests failed to distinguish. To choose this generator we use the following observation about random walks.

\begin{lemma}\label{lem:random-dense}
Let a finitely generated group $\Lambda$ act minimally on a compact space $Y$, and let $\mu$ be a finitely supported probability measure whose support contains a symmetric finite generating set with positive probabilities. If $B\subset\Lambda$ satisfies $\mu^{*k}(B)\to1$, then $By$ is dense in $Y$ for every $y\in Y$.
\end{lemma}
\begin{proof}
Suppose an open nonempty $V\subset Y$ is disjoint from $By$ for some $y$. Put $\nu_k=\mu^{*k}*\delta_y$. Then $\nu_k(V)\le1-\mu^{*k}(B)\to0$. Minimality and compactness give finitely many $g_1,\ldots,g_t\in\Lambda$ with $Y=\bigcup_{j=1}^t g_j^{-1}V$. Choose fixed integers $q_j\ge0$ such that $p_j:=\mu^{*q_j}(g_j)>0$, possible by the generating support. The convolution identity implies
\[
 \nu_{k+q_j}(V)\ge p_j\nu_k(g_j^{-1}V).
\]
Consequently
\[
 1\le\sum_{j=1}^t\nu_k(g_j^{-1}V)
 \le\sum_{j=1}^tp_j^{-1}\nu_{k+q_j}(V)\longrightarrow0,
\]
a contradiction.
\end{proof}

\begin{lemma}\label{lem:extend}
Let $K<\Mod(S)$ be Schottky and suppose $h_\rho(\delta)\ne h_\sigma(\delta)$ for some $\delta\in\NS$. There exists $a\in B_K$ such that $h_\rho(a(\alpha_0))\ne h_\sigma(a(\alpha_0))$.
\end{lemma}
\begin{proof}
By Theorem~\ref{thm:lamination-input} and continuity of the intersection pairing, $H_\rho-H_\sigma$ is continuous on $\mathcal{ML}(S)$. Its nonvanishing locus away from zero is open, invariant under positive rescaling, and contains $\delta$. Its image is therefore a nonempty open set $V\subset\mathbb P\mathcal{ML}(S)$.

By Theorem~\ref{thm:random-extension}, $\mu^{*k}(B_K)\to1$. Apply Lemma~\ref{lem:random-dense} to the minimal action of Theorem~\ref{thm:minimal}. Some $a\in B_K$ sends $[\alpha_0]$ into $V$. Evaluating the two length functions on $a(\alpha_0)$ gives the required inequality.
\end{proof}

\begin{proof}[Proof of Theorem~\ref{thm:orbit}]
Choose a Schottky subgroup $K_0<\Mod(S)$, whose existence follows from Farb and Mosher~\cite[Theorem~1.4]{FarbMosher}. Use the Noetherian ring
$\mathcal A=\prod_{i,j}\mathcal N(M_i\times M_j)$ from the proof of Theorem~\ref{thm:finite}. For $\beta\in\NS$, the element $f_\beta\in\mathcal A$ takes the value $q_\beta(u)-q_\beta(v)$ on a pair of lifts $u,v$ of $\rho,\sigma$. It vanishes there precisely when the two Hilbert lengths of $\beta$ agree.

Start with no test curves and the zero ideal $J_0$. After $j$ steps let $K_j$ be the current Schottky subgroup, let $\beta_i=a_i(\alpha_0)$ be the curves already chosen, and set $J_j=(f_{\beta_1},\ldots,f_{\beta_j})$. If every pair agreeing on these curves satisfies $\sigma\in\{\rho,\rho^\vee\}$, stop. Otherwise choose a pair that agrees on every $\beta_i$ and fails this conclusion. By Theorem~\ref{thm:main}, its lengths differ on some $\delta\in\NS$. Lemma~\ref{lem:extend} now gives $a_{j+1}\in B_{K_j}$ for which $\beta_{j+1}=a_{j+1}(\alpha_0)$ distinguishes this pair. The subgroup $K_{j+1}=\langle K_j,a_{j+1}\rangle$ is again free, finitely generated, and convex cocompact.

Evaluate at any lifts of the chosen pair. All elements of $J_j$ vanish there and $f_{\beta_{j+1}}$ does not. Hence $J_j\subsetneq J_{j+1}$. An infinite construction would give an infinite strictly increasing chain of ideals in $\mathcal A$, so the construction stops after finitely many steps. Let $G$ be the terminal subgroup.

Every chosen $\beta_i$ lies in $G\cdot\alpha_0$. Thus any two characters with equal marked lengths on the whole orbit agree on all the tests, and the stopping condition gives $\sigma\in\{\rho,\rho^\vee\}$. Conversely, conjugation and contragredience preserve the Hilbert length of every curve by~\eqref{eq:hilbert-definition}, which gives equality on $G\cdot\alpha_0$.
\end{proof}

\section*{Declaration of AI Use}

The author engaged in research-related discussions with
ChatGPT during the course of this work and used it to
assist with manuscript preparation in \LaTeX{}.
The author takes full responsibility for the accuracy,
integrity, and scientific contributions of this work.

\end{document}